\documentclass[11pt]{article}

\usepackage[T1]{fontenc}
\usepackage{comment}
\usepackage[utf8]{inputenc}
\usepackage{lmodern}
\usepackage[a4paper,margin=1in]{geometry}
\usepackage{amsmath,amssymb,amsthm}
\usepackage[hidelinks]{hyperref}
\usepackage{authblk}
\usepackage{tikz}
\usepackage{pgfplots}
\usepackage{xcolor}
\usepackage[normalem]{ulem}

\pgfplotsset{compat=1.18}
\usetikzlibrary{arrows.meta,angles,quotes,positioning}
\numberwithin{equation}{section}

\newtheorem{theorem}{Theorem}[section]

\newtheorem{lemma}[theorem]{Lemma}
\newtheorem{corollary}[theorem]{Corollary}
\newtheorem{definition}[theorem]{Definition}
\newtheorem{remark}[theorem]{Remark}

\newcommand{\dd}{\,\mathrm d}

\title{
Entropy-Optimal Diamond Profiles
}

\author[1]{Zhaklin Ghazaryan}
\author[1,$\mathsection$]{Armen Vagharshakyan\thanks{A. Vagharshakyan was supported by the Higher Education and Science Committee of RA (Research Project No 24RL-1A028)}}
\affil[1]{Yerevan State University, Armenia}
\affil[$\mathsection$]{\small{Corresponding author: \textit {avaghars@kent.edu}}}
\date{}

\begin{document}
\maketitle

\begin{abstract}
Developing Tolkowsky's approach within exact geometrical optics, we
formulate a quantitative model for maximizing the Shannon differential
entropy of light reflected by a diamond profile across outgoing
directions.

For a monochromatic ray entering normally through a flat face and
reflecting once, we derive necessary and sufficient conditions for the
reflected component to be transmitted into air. We prove that the entropy
supremum is approached, though not attained, by nontrivial concave profiles
uniquely realizing uniform angular laws; their slopes are inverse
Abelian integrals, and in particular these curves are neither polygonal
nor locally parabolic. Finally, we bound the fraction of incident power
carried by higher-order internal reflections.
\end{abstract}

\section{Introduction}\label{sec:introduction}

Tolkowsky's study \cite{TolkowskyDesign} is an early example of deriving
a diamond profile from geometrical optics. Working with symmetric planar
sections bounded by straight segments, he applied the laws of reflection,
refraction, and total internal reflection, choosing the segment
inclinations through trade-offs between light return and dispersion.
In the present paper, we abandon the restriction to polygonal profiles,
apply the exact Snell--Fresnel laws, and consider the distribution of
outgoing light among different directions as an object of optimization.
We quantify its angular spread by Shannon differential entropy.

For this purpose, we consider a symmetric planar profile illuminated
normally through its flat lower face by monochromatic light. We follow
the component of light that undergoes one reflection at the upper
boundary, returns to the lower face, and is transmitted into air. This
model retains the full Snell--Fresnel laws and the nontrivial dependence
of the outgoing angular distribution on the shape of the profile.

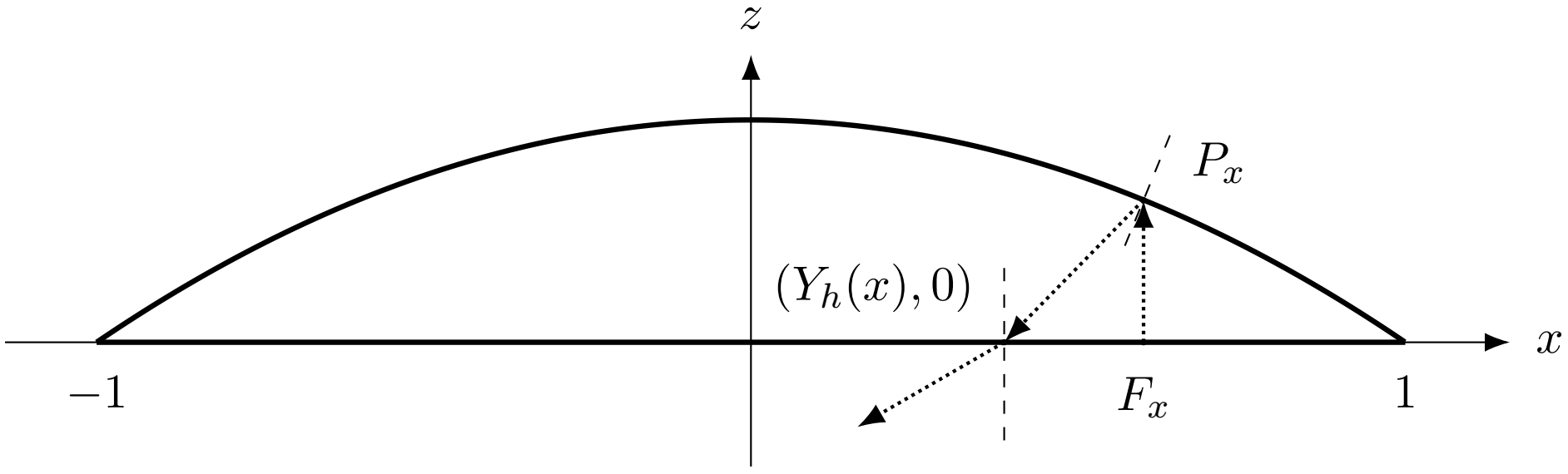
\begin{figure}[t]
\centering
\begin{tikzpicture}[
  x=5.2cm,y=5.2cm,>=Latex,
  profile/.style={very thick},
  axis/.style={thin,-{Latex[length=2mm]}},
  ray/.style={thick,densely dotted,-{Latex[length=2.2mm]}},
  construction/.style={thin,dashed}]
\def\xp{0.60}
\pgfmathsetmacro{\hp}{0.34*(1-\xp*\xp)}
\pgfmathsetmacro{\sp}{-0.68*\xp}
\pgfmathsetmacro{\ye}{\xp+2*\hp*\sp/(1-\sp*\sp)}
\draw[axis] (-1.14,0)--(1.16,0)
 node[right=2pt] {$x$};
\draw[axis] (0,-0.19)--(0,0.44)
 node[above=2pt] {$z$};
\draw[profile] (-1,0)--(1,0);
\draw[profile,domain=-1:1,samples=180,smooth]
 plot (\x,{0.34*(1-\x*\x)});
\coordinate (F) at (\xp,0);
\coordinate (P) at (\xp,\hp);
\coordinate (Y) at (\ye,0);
\coordinate (E) at ({\ye-0.225},-0.13);
\draw[ray] (F)--(P);
\draw[ray] (P)--(Y);
\draw[ray] (Y)--(E);
\draw[construction]
 ({\xp+0.07*\sp},{\hp-0.07})--
 ({\xp-0.11*\sp},{\hp+0.11});
\draw[construction] (\ye,-0.15)--(\ye,0.12);
\fill (F) circle (0.7pt);
\fill (P) circle (0.7pt);
\fill (Y) circle (0.7pt);
\node[below=4pt] at (F) {$F_x$};
\node[above right=0pt and 7pt] at (P) {$P_x$};
\node[above left=3pt and 3pt] at (Y) {$(Y_h(x),0)$};
\node[below=4pt] at (-1,0) {$-1$};
\node[below=4pt] at (1,0) {$1$};
\end{tikzpicture}
\caption{The reflected component considered in the paper.
Solid lines form the boundary, dotted lines represent the ray,
and dashed lines are interface normals.}
\label{fig:one-reflection-geometry}
\end{figure}

To state our main results, we fix the notation. Denote by $n>1$ the
refractive index of diamond relative to air. For a nonnegative function
$h$ on $[-1,1],$ consider the planar profile
\begin{equation*}
 \Omega_h=
 \left\lbrace
 (x,z)\in\mathbb R^2\colon
 -1\le x\le1,\ 0\le z\le h(x)
 \right\rbrace.
\end{equation*}
A vertical ray entering through the lower face at $F_x=(x,0)$ meets
the upper boundary at $P_x=(x,h(x)).$ If $h$ is differentiable at
$x$ and $\left|h^{\prime}(x)\right|\ne 1,$ we denote by
\begin{equation}
 Y_h(x)=x+\frac{2h(x)h^{\prime}(x)}{1-h^{\prime}(x)^2}
 \label{eq:intro-Y}
\end{equation}
the $x$-intercept of the line along the reflected ray at $P_x$
(Figure~\ref{fig:one-reflection-geometry}). Setting
\begin{equation}
 \theta_c=\arcsin\frac{1}{n},
 \qquad
 \kappa=\tan\frac{\theta_c}{2}
 =n-\sqrt{n^2-1},
 \label{eq:intro-kappa}
\end{equation}
we obtain the following criterion for the single-reflection itinerary.

\begin{theorem}[One-reflection criterion]
\label{thm:intro-optical}
Let $h$ be continuous on $[-1,1],$ with $h(\pm1)=0$ and $h>0$ on
$(-1,1),$ and suppose that $h$ is differentiable at $x\in(-1,1).$
Then the component reflected at $P_x$ reaches the lower face without
another encounter with the upper boundary and is transmitted into air
if and only if the following conditions hold:
\begin{equation}
 \left|h^{\prime}(x)\right|<\kappa,
 \qquad
 -1<Y_h(x)<1,
 \label{eq:intro-criterion}
\end{equation}
and
\begin{equation}
 h\bigl((1-\lambda)x+\lambda Y_h(x)\bigr)
 >(1-\lambda)h(x)
 \qquad (0<\lambda<1).
 \label{eq:intro-los}
\end{equation}
In this case, its signed exit angle is
\begin{equation}
 \tau_h(x)=
 \arcsin\frac{-2nh^{\prime}(x)}{1+h^{\prime}(x)^2},
 \label{eq:intro-tau}
\end{equation}
measured from the downward normal and taken positive toward
decreasing $x.$

Moreover, if $h$ is concave on $[-1,1],$ then
\eqref{eq:intro-los} follows automatically from $-1<Y_h(x)<1,$ so
\eqref{eq:intro-criterion} alone is necessary and sufficient.
\end{theorem}

\begin{corollary}[Automatic return and geometric bounds]
\label{cor:intro-geometry}
Assume that $n>2/\sqrt3,$ and let $h$ be continuous and concave on
$[-1,1],$ with $h(\pm1)=0$ and $h>0$ on $(-1,1).$ Suppose that
$\left|h^{\prime}(x)\right|<\kappa$ at every point of differentiability $x\in(-1,1).$
Then $-1<Y_h(x)<1$ holds automatically at every such point, so the
reflected component reaches the lower face without another encounter
with the upper boundary and is transmitted into air. Moreover,
\begin{equation}
 h(x)<\kappa(1-|x|)
 \qquad (-1<x<1),
 \label{eq:intro-flat}
\end{equation}
and if $x\in(0,1)$ is a point of differentiability with
$Y_h(x)<0,$ then
\begin{equation}
 x<\frac{2\kappa^2}{1+\kappa^2}.
 \label{eq:intro-cross}
\end{equation}
Both bounds \eqref{eq:intro-flat} and \eqref{eq:intro-cross} are sharp;
in particular, no such profile sends every ray entering on $(0,1)$
out through $(-1,0).$
\end{corollary}

\begin{remark}[Visible-light values for diamond]
\label{rem:intro-diamond-index}
For visible light, the refractive index of diamond is approximately
$2.407$--$2.451$ (see the visible-wavelength measurements collected
in \cite{EdwardsOchoa1981}), so the condition $n>2/\sqrt3$ in
Corollary~\ref{cor:intro-geometry} holds. For $n=2.407,$ one has
$\kappa\approx0.21756$; hence \eqref{eq:intro-flat} limits the
height-to-width ratio to $h(0)/2<0.10878,$ while the threshold in
\eqref{eq:intro-cross} is approximately $0.0904.$
\end{remark}

We now turn to the intensity distribution of the exiting light. We remark
that under the one-reflection criterion \eqref{eq:intro-criterion}, the
first reflection at the upper boundary cannot be total; the exiting
component is therefore governed by partial Fresnel reflection at the upper
boundary and Fresnel transmission at the lower face. Our second main
result maximizes the angular spread of this weighted output.

In order to state this result, we introduce the remaining notation. Let
$R_s(\theta)$ and $R_p(\theta)$ denote the internal Fresnel
intensity reflectances, and let $T_0=4n/(n+1)^2$ be the
normal-incidence transmittance from air into diamond. For
$t\in[0,\kappa)$ with $\alpha=\arctan t,$ denote by $J(t)$ the
fraction of the incident unpolarized power carried by the exiting
component at slope magnitude $t,$
\begin{equation}
 J(t)=\frac{T_0}{2}
 \left[
 R_s(\alpha)(1-R_s(2\alpha))
 +
 R_p(\alpha)(1-R_p(2\alpha))
 \right],
 \label{eq:intro-J}
\end{equation}
and by
\begin{equation}
 \Theta(t)=\arcsin\frac{2nt}{1+t^2}
 \qquad (0\le t<\kappa)
 \label{eq:intro-Theta}
\end{equation}
the corresponding exit-angle magnitude from \eqref{eq:intro-tau}.

For an even profile $h$ whose slope magnitude $t=-h^{\prime}$ satisfies
$0\le t(x)<\kappa$ almost everywhere on $(0,1),$ the normalized
outgoing angular law on $[0,\pi/2)$ under uniform normal illumination
is
\begin{equation}
 \nu_h=
 \frac{(\Theta\circ t)_{\#}\bigl(J(t(x))\,\dd x\bigr)}{L_h},
 \qquad
 L_h=\int_0^1 J(t(x))\,\dd x,
 \label{eq:intro-law}
\end{equation}
and whenever $\nu_h$ has a density $p_h$ with respect to Lebesgue
measure $\dd\theta$ on $(0,\pi/2),$ its Shannon differential
entropy is
\begin{equation}
 \mathcal S[h]=
 -\int_0^{\pi/2} p_h(\theta)\log p_h(\theta)\,\dd\theta.
 \label{eq:intro-entropy}
\end{equation}

Whereas Theorem~\ref{thm:intro-optical} requires only continuity and
pointwise differentiability (with concavity simplifying the
criterion), guaranteeing that $\nu_h$ is absolutely continuous calls
for symmetry, $C^2$-regularity, and strict monotonicity of the slope
on $(0,1).$ We therefore work in the following class of profiles.

\begin{definition}[Admissible profiles]
\label{def:intro-admissible}
Let $\mathcal A_n^{\mathrm{ent}}$ denote the class of even,
continuous, concave functions $h$ on $[-1,1]$ with $h(\pm1)=0,$
$h>0$ on $(-1,1),$ and $h\in C^2(0,1),$ such that $t=-h^{\prime}$
satisfies
\begin{equation}
 0\le t(x)<\kappa,
 \qquad
 t^{\prime}(x)>0
 \qquad (0<x<1),
 \label{eq:intro-adm}
\end{equation}
and the entropy $\mathcal S[h]$ is finite.
\end{definition}

In this class, we obtain the following result.

\begin{theorem}[Entropy and realization]
\label{thm:intro-entropy}
Assume that $n>2/\sqrt3.$ Then
\begin{equation}
 \sup_{h\in\mathcal A_n^{\mathrm{ent}}}
 \mathcal S[h]=\log\frac{\pi}{2},
 \label{eq:intro-bound}
\end{equation}
and this supremum is not attained in $\mathcal A_n^{\mathrm{ent}}.$

Moreover, for every $T\in(0,\kappa)$ there is a unique profile
$h_T\in\mathcal A_n^{\mathrm{ent}}$ whose slope $t_T=-h_T^{\prime}$
satisfies $t_T(0^+)=0$ and $t_T(1^-)=T$ and whose normalized
angular law $\nu_{h_T}$ is uniform on $[0,\Theta(T)].$ Specifically,
its slope is given by
\begin{equation}
 t_T(x)=\mathcal E_n^{-1}\bigl(x\,\mathcal E_n(T)\bigr),
 \qquad
 \mathcal E_n(t)=\int_0^t\frac{\Theta^{\prime}(u)}{J(u)}\,\dd u
 \qquad (0\le t<\kappa),
 \label{eq:intro-reconstruction}
\end{equation}
where $\mathcal E_n$ is strictly increasing on $[0,\kappa).$

As $T\uparrow\kappa,$ one has
$\mathcal S\left[h_T\right]=\log\Theta(T)\to\log\left(\pi/2\right),$ whereas
$\mathcal E_n(T)\to\infty$ and the transported power fraction
$L_{h_T}$ tends to $0.$
\end{theorem}

\begin{remark}[Scope of the entropy functional]
\label{rem:intro-entropy-scope}
The functional $\mathcal S[h]$ is the entropy of the normalized,
Fresnel-weighted distribution of first-return exit-angle magnitudes
with respect to the planar angular measure $\dd\theta.$ It expresses
a specific optical objective: the exiting power should be distributed
as evenly as possible among the available directions. Shannon entropy
penalizes angular concentration and uniquely selects equal brightness
per unit planar angle, thus quantifying one component of optical
vividness.
\end{remark}

\begin{remark}[Proof strategy: isoperimetric decoupling versus optimal control]
\label{rem:intro-decoupling}
A direct optimal-control approach would treat the slope $t$ as a
control variable and form a Pontryagin system, coupling the ray map,
the Fresnel weight, the normalization $L_h,$ and the geometric
profile constraints from the outset.

Instead, because both the exit
angle $\Theta(t)$ and the power fraction $J(t)$ depend locally on
the same slope variable $t,$ the proof proceeds by an isoperimetric
reduction: first, maximizing Shannon entropy over probability laws on
$(0,\pi/2)$ uniquely selects the uniform law; second, one solves the
exact inverse reconstruction problem of realizing uniform laws on
$[0,\Theta(T)]$ by concave profiles in
$\mathcal A_n^{\mathrm{ent}}.$ Thus the entropy inequality selects
the target distribution, while the Snell--Fresnel reconstruction
determines the profile uniquely once its endpoint slopes are fixed.
Non-attainment in $\mathcal A_n^{\mathrm{ent}}$ and the vanishing
of $L_{h_T}$ as $T\uparrow\kappa$ both reflect the divergence of
the reconstruction integral $\mathcal E_n(T)$ at the critical slope
$\kappa.$
\end{remark}

The reconstruction formula \eqref{eq:intro-reconstruction} also
determines the analytic class of the realizing profiles.

\begin{theorem}[Structure of the realizing profiles]
\label{thm:intro-abelian}
Assume that $n>2/\sqrt3$ and $T\in(0,\kappa),$ and let
$h_T\in\mathcal A_n^{\mathrm{ent}}$ be the realizing profile of
Theorem~\ref{thm:intro-entropy} with slope $t_T=-h_T^{\prime}.$ On the finite
algebraic cover defined by
\begin{equation}
 a^2=1+(1-n^2)t^2,
 \qquad
 b^2=(1+t^2)^2-4n^2t^2,
 \label{eq:intro-cover}
\end{equation}
the differential $\Theta^{\prime}(t)J(t)^{-1}\,\dd t$ is algebraic; hence,
up to affine rescaling of the argument, $t_T$ is an inverse branch of
an Abelian integral. Moreover, $t_T$ is not affine on any nonempty
open subinterval of $(0,1)$; in particular, $h_T$ is neither
polygonal nor locally parabolic on any open interval.
\end{theorem}

Finally, the first-return component does not exhaust the light that
eventually leaves the profile through the lower face. The following
bound controls the contribution of subsequent internal reflections.

\begin{theorem}[Bound on higher-order reflections]
\label{thm:intro-higher-order}
For $t\in[0,\kappa)$ with $\alpha=\arctan t,$ set
\begin{equation*}
 Q_k(t)=T_0 R_k(\alpha)R_k(2\alpha) \quad (k\in\{s,p\}),
 \qquad
 Q(t)=\frac{Q_s(t)+Q_p(t)}{2}.
\end{equation*}
For any $h\in\mathcal A_n^{\mathrm{ent}}$ with $t=-h^{\prime},$ the power
carried by descendants of the component reflected internally at the
lower face is at most $\int_0^1 Q(t(x))\,\dd x.$ Moreover, the same
quantity bounds in total variation the difference between the
first-return angular measure and the measure combining the first-return
component with its later descendants (excluding the component
transmitted through the upper boundary).
\end{theorem}

\begin{remark}[Magnitude of higher-order reflections for diamond]
\label{rem:intro-higher-order-values}
For $n=2.407,$ the sum
$J(t)+Q(t)=\frac{T_0}{2}\bigl(R_s(\alpha)+R_p(\alpha)\bigr)$
varies only slightly across $[0,\kappa),$ remaining between
$0.1415$ and $0.1429.$ 

Along the near-extremal family $h_T$ of
Theorem~\ref{thm:intro-entropy}, at $\Theta(T)=75^\circ$
($T\approx 0.2095$) the first-return power is
$L_{h_T}\approx 0.111$ ($11.1\%$ of the incident power) while the
upper bound $\int_0^1 Q(t_T(x))\,\dd x$ in
Theorem~\ref{thm:intro-higher-order} is approximately $0.030$
($3.0\%$). At $\Theta(T)=85^\circ$ ($T\approx 0.2167$), where
$\mathcal S[h_T]$ is within $0.057$ of the supremum
$\log(\pi/2),$ one has $L_{h_T}\approx 0.103$ ($10.3\%$) and
$\int_0^1 Q(t_T(x))\,\dd x\approx 0.039$ ($3.9\%$). As
$T\uparrow\kappa,$ however, $L_{h_T}\to 0$ while
$\int_0^1 Q(t_T(x))\,\dd x$ increases to
$Q(\kappa)=\frac{T_0}{2}\bigl(R_s(\theta_c/2)+R_p(\theta_c/2)\bigr)\approx 0.143$
($14.3\%$).
\end{remark}

We conclude the introduction with a brief overview of the relevant
literature and the organization of the paper. 

On the optical and
gemological side, Tolkowsky's monograph \cite{TolkowskyDesign}
optimized a prescribed faceted architecture by balancing crown entry,
pavilion reflection, crown exit, and dispersion, whereas his doctoral
thesis \cite{TolkowskyGrinding} treated the mechanics of abrading and
polishing diamond. Subsequent computational studies used
three-dimensional ray tracing to compare faceted families through
quantitative metrics for brilliance \cite{HemphillEtAl1998} and fire
\cite{ReinitzEtAl2001}. Modern laboratory grading systems further
combine light return with scintillation, leakage, durability, polish,
symmetry, and retained weight \cite{MosesEtAl2004}, alongside
dedicated light-performance and contrast criteria \cite{IGI2024}. The
present problem is narrower physically but broader geometrically: the
profile varies over an infinite-dimensional class of concave curves,
and the first-return component is treated analytically under the exact
Snell--Fresnel laws.

On the mathematical side, our inverse reconstruction step is related to
freeform illumination optics, where flux conservation links an optical
surface to a prescribed target distribution via nonlinear partial
differential equations of Jacobian or Monge--Amp\`ere type. For the
formulation of freeform illumination design as a nonlinear boundary
value problem for the elliptic Monge--Amp\`ere equation, see
\cite{WuEtAl2013}; for numerical methods addressing the associated
transport boundary condition, see \cite{BoonkkampEtAl2015}; and for a
two-step ray-mapping approach that computes an optimal transport map
before reconstructing the surface from its normals, see
\cite{FengFroeseLiang2016}. In contrast to prescribed-output design,
the target angular law here is not given in advance: it is first
selected by an isoperimetric principle, with Fresnel weighting
entering before normalization, and only then realized exactly by a
concave profile.

The paper follows the order in which the problem develops.
Section~\ref{sec:one-reflection} traces the reflected ray and proves
the one-reflection criterion of Theorem~\ref{thm:intro-optical} and
the geometric bounds of Corollary~\ref{cor:intro-geometry}.
Section~\ref{sec:entropy-realization} computes the transported Fresnel
power, constructs the outgoing angular law, and separates entropy
maximization from exact profile reconstruction to prove
Theorem~\ref{thm:intro-entropy}.
Section~\ref{sec:profile-structure} proves Theorem~\ref{thm:intro-abelian},
establishing the Abelian-integral structure of the realizing profiles
and returning to the original optical question.
Finally, Section~\ref{sec:higher-order} proves the higher-order
reflection bound of Theorem~\ref{thm:intro-higher-order} and evaluates
it along the near-extremal family.

% ======================================================================
\section[One-reflection criterion and geometric bounds]{One-reflection criterion and geometric bounds
}\label{sec:one-reflection}

The aim of this section is to prove
Theorem~\ref{thm:intro-optical} and Corollary~\ref{cor:intro-geometry}.
Throughout, we use the notation for $\Omega_h,$ $F_x,$ $P_x,$
$Y_h(x),$ $\theta_c,$ and $\kappa$ introduced in
Section~\ref{sec:introduction} (see
\eqref{eq:intro-Y}--\eqref{eq:intro-kappa} and
Figure~\ref{fig:one-reflection-geometry}).

\subsection{The reflected ray}\label{sec:ray}

\begin{proof}[Proof of Theorem~\ref{thm:intro-optical}]
Under the hypotheses of Theorem~\ref{thm:intro-optical},
a vertical ray entering at $F_x=(x,0)$
with direction $d=(0,1)$ remains inside $\Omega_h$
until it reaches the upper boundary at
$P_x=(x,h(x)).$
Since $h$ is differentiable at $x,$
an
upward unit normal to the graph at $P_x$ is
\begin{equation*}
 N_x=\frac{(-h^{\prime}(x),1)}{\sqrt{1+h^{\prime}(x)^2}}.
\end{equation*}
Specular reflection gives the reflected unit direction
\begin{equation}
 r_x=d-2\left(d\cdot N_x\right)N_x
 =
 \left(
 \frac{2h^{\prime}(x)}{1+h^{\prime}(x)^2},
 -\frac{1-h^{\prime}(x)^2}{1+h^{\prime}(x)^2}
 \right).
 \label{eq:reflected}
\end{equation}
Thus the reflected ray
moves downward exactly when $\left|h^{\prime}(x)\right|<1$; otherwise
its vertical component is nonnegative and it cannot reach the lower
face $z=0.$ In the downward case $\left|h^{\prime}(x)\right|<1,$
the ray $P_x+sr_x$ ($s>0$) meets $z=0$ at
$(Y_h(x),0),$ where $Y_h(x)$ is given by \eqref{eq:intro-Y}.
Because $h(\pm1)=0$ and $h>0$ on $(-1,1),$ it
meets the lower face without hitting the upper boundary
at the endpoints precisely when $-1<Y_h(x)<1.$

The open reflected segment from $P_x$ to
$(Y_h(x),0)$ is parametrized by
$\bigl((1-\lambda)x+\lambda Y_h(x),(1-\lambda)h(x)\bigr)$ for
$0<\lambda<1$; hence it stays strictly below the upper boundary --- and
has no second encounter with it --- if and only if \eqref{eq:intro-los}
holds.

Let $\alpha=\arctan\left|h^{\prime}(x)\right|.$ For $\left|h^{\prime}(x)\right|<1,$
the angle $\varphi$ between $r_x$ and the downward
normal $(0,-1)$ satisfies
$\cos\varphi=(1-h^{\prime}(x)^2)/(1+h^{\prime}(x)^2)=\cos(2\alpha),$ so
the reflected ray meets the lower face at internal incidence angle
$2\alpha.$  Since $n>1,$ we have $\kappa<1$;
downward motion and transmission into air are
therefore equivalent to
\begin{equation}
 2\alpha<\theta_c,
 \qquad\text{or equivalently}\qquad
 \left|h^{\prime}(x)\right|<\kappa.
 \label{eq:critical}
\end{equation}
Because every step above is reversible, the conditions
\eqref{eq:intro-criterion} and \eqref{eq:intro-los} are necessary and
sufficient for single-reflection transmission into air.

When these conditions hold, the horizontal component of
$r_x$ in \eqref{eq:reflected} shows that the signed sine of the
internal incidence angle --- taken positive toward decreasing $x$ --- is
$-2h^{\prime}(x)/(1+h^{\prime}(x)^2).$ Snell's law at the lower interface
therefore gives \eqref{eq:intro-tau}.

Finally, if $h$ is concave on
$[-1,1]$ and $-1<Y_h(x)<1,$ then, for $0<\lambda<1,$
\begin{equation*}
 h\bigl((1-\lambda)x+\lambda Y_h(x)\bigr)
 \ge
 (1-\lambda)h(x)+\lambda h(Y_h(x))
 >
 (1-\lambda)h(x),
\end{equation*}
where the strict inequality uses $h>0$ on
$(-1,1).$ Thus \eqref{eq:intro-los} holds automatically, so
\eqref{eq:intro-criterion} alone is necessary and sufficient.
\end{proof}

\subsection{Consequences for a concave profile}
\label{sec:geometry}

We now turn to Corollary~\ref{cor:intro-geometry} and
specialize to concave profiles satisfying the critical-slope bound of
Theorem~\ref{thm:intro-optical}. To express the automatic-return
condition compactly, put
\begin{equation}
 c_\kappa=\frac{2\kappa^2}{1-\kappa^2}.
 \label{eq:ck}
\end{equation}
The inequality $c_\kappa<1$ is equivalent to
$\kappa<1/\sqrt3,$ hence to $n>2/\sqrt3$
by \eqref{eq:intro-kappa}.

\begin{lemma}[Automatic return]\label{lem:auto-return}
Assume that $h$ is 
continuous and concave on
$[-1,1],$ with $h(\pm1)=0,$ $h>0$ on
$(-1,1),$ and $\left|h^{\prime}\right|<\kappa$
at every point of differentiability in $(-1,1).$
If $c_\kappa<1,$ then $-1<Y_h(x)<1$ at every point of
differentiability.
\end{lemma}

\begin{proof}
Since $h$ is concave with $\left|h^{\prime}\right|<\kappa$ almost
everywhere, it is $\kappa$-Lipschitz on $[-1,1]$; together with the
 endpoint conditions
$h(\pm1)=0,$ this gives
\begin{equation*}
 h(x)\le\kappa\min\{1-x,1+x\}.
\end{equation*}
Consequently, since $\left|h^{\prime}(x)\right|<\kappa<1,$
\eqref{eq:intro-Y} yields
\begin{equation*}
 |Y_h(x)-x|
 <
 c_\kappa\min\{1-x,1+x\}.
\end{equation*}
If $h^{\prime}(x)\le0,$ then $Y_h(x)\le x<1$ and
\begin{equation*}
 Y_h(x)>x-c_\kappa(1+x)=-1+(1-c_\kappa)(1+x)>-1.
\end{equation*}
The other case $h^{\prime}(x)>0$ is symmetric.
\end{proof}

\begin{lemma}[Sharp flatness]\label{lem:flatness}
Under the assumptions
of Lemma~\ref{lem:auto-return} (without requiring
$c_\kappa<1$), \eqref{eq:intro-flat} holds,
and $\kappa$ is sharp as a supremum.
\end{lemma}

\begin{proof}
For $0\le x<1,$ absolute continuity of $h$ gives
\begin{equation*}
 h(x)=\int_x^1-h^{\prime}(u)\,\dd u
\le\int_x^1\left|h^{\prime}(u)\right|\,\dd u
 <\kappa(1-x),
\end{equation*}
where the strict inequality holds because
$\left|h^{\prime}(u)\right|<\kappa$ almost everywhere on $(x,1).$
The other half is symmetric.
Sharpness follows from
$h_\varepsilon(x)=(\kappa-\varepsilon)(1-|x|)$
($0<\varepsilon<\kappa$)
or from smooth concave approximations.
\end{proof}

\begin{lemma}[Rays crossing the axis]\label{lem:crossing}
Under the assumptions of Lemma~\ref{lem:flatness},
if $x\in(0,1)$ is a point of differentiability
such that the ray entering at $x$ exits through the opposite half
(i.e.\ $Y_h(x)<0$),
then \eqref{eq:intro-cross} holds.
The constant is sharp as a supremum.
\end{lemma}

\begin{proof}
Since $x>0,$ $h(x)>0,$ and $\left|h^{\prime}(x)\right|<\kappa<1,$
the condition $Y_h(x)<0$ forces $h^{\prime}(x)<0.$
Writing $t=-h^{\prime}(x)\in(0,\kappa),$ the condition
$Y_h(x)<0$ and Lemma~\ref{lem:flatness} give
\begin{equation*}
 x<
 \frac{2th(x)}{1-t^2}
 <
 \frac{2\kappa^2}{1-\kappa^2}(1-x),
\end{equation*}
which is equivalent to \eqref{eq:intro-cross}.
The tent profiles $h_\varepsilon$ above give
sharpness.
\end{proof}

\begin{proof}[Proof of Corollary~\ref{cor:intro-geometry}]
Since $n>2/\sqrt3$ is equivalent to $c_\kappa<1,$
Lemma~\ref{lem:auto-return} yields $-1<Y_h(x)<1$ at every point of
differentiability $x\in(-1,1),$ and Theorem~\ref{thm:intro-optical}
gives the single-reflection exit into air. The sharp bounds
\eqref{eq:intro-flat} and \eqref{eq:intro-cross} are
Lemmas~\ref{lem:flatness} and~\ref{lem:crossing}. Finally,
$2\kappa^2/(1+\kappa^2)<1$ since $\kappa<1,$ so no such profile
sends every ray entering on $(0,1)$ out through $(-1,0).$
\end{proof}

% ======================================================================
\section[Entropy maximization and profile reconstruction]{
Entropy maximization and profile reconstruction
}\label{sec:entropy-realization}

The aim of this section is to prove
Theorem~\ref{thm:intro-entropy}. Throughout, we work with the notation
\eqref{eq:intro-J}--\eqref{eq:intro-entropy} and the admissible class
$\mathcal A_n^{\mathrm{ent}}$ of Definition~\ref{def:intro-admissible};
we assume $n>1$ for the Fresnel and angular-law formulas below, and
$n>2/\sqrt3$ when invoking Corollary~\ref{cor:intro-geometry} for
profile realization.

\subsection{Fresnel power}\label{sec:fresnel}

Recall from Theorem~\ref{thm:intro-optical} that for a
ray entering at slope magnitude $t=\left|h^{\prime}(x)\right|<\kappa$ with
$\alpha=\arctan t,$ the internal incidence angles are $\alpha$ at
the upper boundary and $2\alpha$ at the lower face, with
$\alpha<2\alpha<\theta_c$; hence the first reflection at the upper
boundary is partial rather than total.
For passage from index $n_1$ to $n_2,$ Snell's law is
$n_1\sin\theta_i=n_2\sin\theta_t,$ and the polarized intensity
reflectances are \cite{BornWolf1999}
\begin{align}
 R_s(\theta_i)
 &=
 \left(
 \frac{n_1\cos\theta_i-n_2\cos\theta_t}
 {n_1\cos\theta_i+n_2\cos\theta_t}
 \right)^2,
 \label{eq:Rs}\\
 R_p(\theta_i)
 &=
 \left(
 \frac{n_2\cos\theta_i-n_1\cos\theta_t}
 {n_2\cos\theta_i+n_1\cos\theta_t}
 \right)^2.
 \label{eq:Rp}
\end{align}
At normal entry ($n_1=1,$ $n_2=n,$ $\theta_i=0$),
the transmittance is $T_0=4n/(n+1)^2.$
Propagating each polarization $k\in\{s,p\}$ through
entry, upper reflection ($n_1=n,$ $n_2=1,$
$\theta_i=\alpha$), and lower transmission ($n_1=n,$
$n_2=1,$ $\theta_i=2\alpha$), and averaging over the two
polarizations, gives \eqref{eq:intro-J}.

For explicit calculation, recall \eqref{eq:intro-cover}
and set
\begin{equation}
 a(t)=\sqrt{1+(1-n^2)t^2},
 \qquad
 b(t)=\sqrt{(1+t^2)^2-4n^2t^2}
\qquad (0\le t\le\kappa).
 \label{eq:ab}
\end{equation}
Since $\cos\alpha=(1+t^2)^{-1/2},$
$\cos(2\alpha)=(1-t^2)/(1+t^2),$ and the corresponding cosines of the
refracted angles into air are $a(t)(1+t^2)^{-1/2}$ and
$b(t)/(1+t^2),$ formulas \eqref{eq:Rs}--\eqref{eq:Rp} yield
\begin{equation*}
 R_s(\alpha)=
 \left(\frac{n-a}{n+a}\right)^2,
 \qquad
 R_p(\alpha)=
 \left(\frac{1-na}{1+na}\right)^2,
\end{equation*}
and
\begin{equation*}
 1-R_s(2\alpha)=
 \frac{4n(1-t^2)b}{(n(1-t^2)+b)^2},
 \qquad
 1-R_p(2\alpha)=
 \frac{4n(1-t^2)b}{((1-t^2)+nb)^2}.
\end{equation*}
Consequently, \eqref{eq:intro-J} becomes
\begin{align}
J(t)={}&
\frac{8n^2}{(n+1)^2}(1-t^2)b(t)
\Bigg[
\frac1{(n(1-t^2)+b(t))^2}
\left(\frac{n-a(t)}{n+a(t)}\right)^2
\nonumber\\
&\hspace{25mm}
+
\frac1{((1-t^2)+nb(t))^2}
\left(\frac{1-na(t)}{1+na(t)}\right)^2
\Bigg].
\label{eq:Jexplicit}
\end{align}
Because $\kappa<1<n,$ on $[0,\kappa)$ one has
$1-t^2>0,$ $b(t)>0,$ and $0<a(t)\le 1<n$; hence
$J(t)>0$ for $0\le t<\kappa,$
$J(0)>0,$ and $J(t)\to0$ as $t\uparrow\kappa.$

\subsection{The angular distribution}\label{sec:law}

The map $\Theta$ in \eqref{eq:intro-Theta} is
strictly increasing from $[0,\kappa)$ onto $[0,\pi/2),$ with
\begin{equation}
 \Theta^{\prime}(t)=
 \frac{2n(1-t^2)}
 {(1+t^2)\sqrt{(1+t^2)^2-4n^2t^2}}
=\frac{2n(1-t^2)}{(1+t^2)b(t)}.
 \label{eq:Thetap}
\end{equation}
For an even concave profile $h$ on $[-1,1]$ with
$h(\pm1)=0,$ $h>0$ on $(-1,1),$ and $\left|h^{\prime}\right|<\kappa$ almost
everywhere, both the exit-angle magnitude
$\left|\tau_h(x)\right|=\Theta\left(\left|h^{\prime}(x)\right|\right)$ from \eqref{eq:intro-tau} and the power
fraction $J\left(\left|h^{\prime}(x)\right|\right)$ are even in $x,$ while $t(x)=-h^{\prime}(x)$
satisfies $0\le t(x)<\kappa$ almost everywhere on $(0,1).$ Hence the
distribution of exit-angle magnitudes over $(-1,1)$ coincides with
that over $(0,1),$ and $J>0$ on $[0,\kappa)$ implies $L_h>0.$
For uniformly distributed normal incident light, the
unnormalized and normalized laws from
\eqref{eq:intro-law} are
\begin{equation}
 \mu_h^{(1)}=
(\Theta\circ t)_\#
 \bigl(J(t(x))\,\dd x\bigr),
 \qquad
 L_h=\int_0^1J(t(x))\,\dd x,
 \qquad
 \nu_h=\frac{\mu_h^{(1)}}{L_h}.
 \label{eq:law}
\end{equation}
For every bounded Borel function $f$ on
$[0,\pi/2),$
\begin{equation*}
 \int_0^{\pi/2} f(\theta)\,\dd\nu_h(\theta)
 =
 \frac1{L_h}
 \int_0^1f(\Theta(t(x)))J(t(x))\,\dd x.
\end{equation*}
The signed law of $\tau_h$ is the even
symmetrization of $\nu_h.$ We optimize the law of angular magnitudes.

\subsection{The entropy problem}\label{sec:entropy}

For $h\in\mathcal A_n^{\mathrm{ent}},$ the
conditions $h\in C^2(0,1)$ and $t^{\prime}>0$ in
Definition~\ref{def:intro-admissible} imply that the map
$x\mapsto\Theta(t(x))$ is a strictly increasing
$C^1$-diffeomorphism from $(0,1)$ onto
$\bigl(\Theta(t(0^+)),\Theta(t(1^-))\bigr)\subset(0,\pi/2).$
Consequently, $\nu_h$ is absolutely continuous with respect to
Lebesgue measure, and its  density
$p_h$ satisfies
\begin{equation}
 p_h(\Theta(t(x)))
 =
 \frac{J(t(x))}
 {L_h\Theta^{\prime}(t(x))t^{\prime}(x)}
\qquad (0<x<1).
 \label{eq:density}
\end{equation}
We extend $p_h$ by zero outside its angular interval.

\begin{lemma}[Maximum entropy on the angular interval]
\label{lem:maxent}
If $p$ is a probability density on $[0,\pi/2]$ with finite
differential entropy, then
\begin{equation*}
 -\int_0^{\pi/2}p(\theta)\log p(\theta)\,\dd\theta
 \le
 \log\frac{\pi}{2},
\end{equation*}
with equality if and only if $p=2/\pi$ almost everywhere.
\end{lemma}

\begin{proof}
Let $u_{\ast}(\theta)=\left(2/\pi\right)\mathbf1_{\left[0,\pi/2\right]}(\theta).$
Nonnegativity of relative entropy \cite{CoverThomas2006} gives
\begin{equation*}
 0\le D\left(p\|u_{\ast}\right)
 =
 \int_0^{\pi/2} p\log p\,\dd\theta+\log\frac{\pi}{2}.
\end{equation*}
Equality holds precisely when $p=u_*$ almost everywhere.
\end{proof}

\begin{remark}[Decoupling via the angular density]
As noted in Remark~\ref{rem:intro-decoupling},
treating $t$ directly as a control hides
formula \eqref{eq:density} 
inside the state description. Passing first to the angular density
separates the universal isoperimetric statement
(Lemma~\ref{lem:maxent}) from the optical
reconstruction problem of realizing truncated uniform
densities in $\mathcal A_n^{\mathrm{ent}}.$
\end{remark}

\subsection{Reconstruction of the profile}
\label{sec:reconstruction}

Assume now that $n>2/\sqrt3.$
Uniform angular output in \eqref{eq:density} requires
\begin{equation}
 t^{\prime}(x)=C\frac{J(t(x))}{\Theta^{\prime}(t(x))}
 \label{eq:ode}
\end{equation}
for some $C>0.$
Fix $0<T<\kappa,$ put $A_T=\Theta(T),$ and define
$\mathcal E_n$ by \eqref{eq:intro-reconstruction}.
Since $J$ and $\Theta^{\prime}$ are positive and
continuous on $[0,\kappa),$ $\mathcal E_n$ is strictly increasing
and $C^1$ on $[0,\kappa).$
Define
\begin{equation}
 t_T(x)=
\mathcal E_n^{-1}
 \bigl(x\,\mathcal E_n(T)\bigr),
 \qquad
 h_T(x)=\int_x^1t_T(u)\,\dd u
\qquad (0\le x\le 1),
 \label{eq:profile}
\end{equation}
and extend $h_T$ evenly to $[-1,1].$
Then
\begin{equation}
 t_T^{\prime}(x)=
 \mathcal E_n(T)
 \frac{J(t_T(x))}{\Theta^{\prime}(t_T(x))}>0
 \qquad (0\le x\le 1).
 \label{eq:profileode}
\end{equation}

\begin{lemma}[Admissibility]\label{lem:admissible}
Assume that $n>2/\sqrt3.$
For every $0<T<\kappa,$
$h_T\in\mathcal A_n^{\mathrm{ent}}.$
It is strictly concave on $(0,1),$ and its even extension
is continuously differentiable at the origin.
\end{lemma}

\begin{proof}
The inverse-function theorem gives
$t_T\in C^1([0,1]).$
Hence $h_T^{\prime}=-t_T$ and $h_T^{\prime\prime}=-t_T^{\prime}<0$ on
$(0,1).$
Moreover, $0\le t_T\le T<\kappa,$
$h_T(1)=0,$ and $h_T(x)>0$ for $0\le x<1.$
Since $t_T(0)=0,$ the even extension is $C^1$
at the origin, and hence concave on $[-1,1].$
By \eqref{eq:profileode}, $t_T^{\prime}$ is bounded above
and below by positive constants on $[0,1]$; hence $p_{h_T}$ in
\eqref{eq:density} is bounded on $[0,A_T],$ so
$\mathcal S[h_T]$ is finite.
Theorem~\ref{thm:intro-optical} and
Corollary~\ref{cor:intro-geometry} (proved in
Section~\ref{sec:one-reflection})
give the required itinerary.
\end{proof}

\begin{lemma}[Exact uniformity and uniqueness]
\label{lem:uniform}
Assume that $n>2/\sqrt3$ and $0<T<\kappa.$
The normalized angular law $\nu_{h_T}$ generated
by $h_T$ has density
\begin{equation*}
 p_{h_T}(\theta)=
 \frac1{A_T}\mathbf1_{[0,A_T]}(\theta).
\end{equation*}
Moreover, $h_T$ is the unique profile in
$\mathcal A_n^{\mathrm{ent}}$ with
$t(0^+)=0$ and $t(1^-)=T$
having this law.
\end{lemma}

\begin{proof}
Substituting \eqref{eq:profileode} into \eqref{eq:density}
gives
\begin{equation*}
 p_{h_T}(\Theta(t_T(x)))=
 \frac1{L_{h_T}\mathcal E_n(T)}
 \qquad (0<x<1),
\end{equation*}
so the density is constant on $(0,A_T)$ and
therefore equals $A_T^{-1}.$
Also, changing variables $u=t_T(x)$ via
\eqref{eq:profileode} gives
\begin{equation}
 L_{h_T}=
 \frac1{\mathcal E_n(T)}
 \int_0^T\Theta^{\prime}(u)\,\dd u
 =
 \frac{A_T}{\mathcal E_n(T)}.
 \label{eq:LT}
\end{equation}
If another profile $h\in\mathcal A_n^{\mathrm{ent}}$ has the same
endpoint slopes $t(0^+)=0,$ $t(1^-)=T$ and uniform
density $A_T^{-1}$ on $(0,A_T),$ then
continuity of $p_h\circ\Theta\circ t$ on $(0,1)$
and \eqref{eq:density} give $t^{\prime}=CJ/\Theta^{\prime}$ on
$(0,1)$ with $C=A_T/L_h.$
Hence $(\mathcal E_n(t(x)))^{\prime}=C,$ and the endpoint
limits yield
$\mathcal E_n(t(x))=x\,\mathcal E_n(T).$
Thus $t=t_T$ and (since $h(1)=h_T(1)=0$ and both
are even) $h=h_T.$
\end{proof}

The behavior of the reconstruction integral at the critical slope
is needed both to determine the limiting transmitted power and
to establish that the entropy supremum is not attained.

\begin{lemma}[Critical-endpoint behavior]
\label{lem:endpoint}
For $n>1,$ as $T\uparrow\kappa,$
\begin{equation}
 \mathcal E_n(T)\longrightarrow+\infty,
 \qquad
 L_{h_T}=\frac{\Theta(T)}{\mathcal E_n(T)}
 \longrightarrow0.
 \label{eq:endpoint}
\end{equation}
More precisely, there exist positive constants $c_1,c_2$
and $t_0<\kappa$ such that
\begin{equation}
 \frac{c_1}{\kappa-t}
 \le
 \mathcal E_n^{\prime}(t)
 \le
 \frac{c_2}{\kappa-t},
 \qquad t_0<t<\kappa.
 \label{eq:endpoint-estimate}
\end{equation}
Consequently, $\mathcal E_n(T)$ diverges logarithmically
as $T\uparrow\kappa.$
\end{lemma}

\begin{proof}
Recall from \eqref{eq:ab} that
\begin{equation*}
 b(t)^2=(1+t^2)^2-4n^2t^2.
\end{equation*}
The definition \eqref{eq:intro-kappa} of $\kappa$
implies that $b(\kappa)=0.$
Moreover,
\begin{equation*}
 \frac{\dd}{\dd t}b(t)^2
 =
 4t\left(1+t^2-2n^2\right),
\end{equation*}
which is strictly negative at $t=\kappa$ (since
$\kappa<1<n$).
Thus $b(t)^2$ has a simple zero at $\kappa,$ and
\begin{equation}
 b(t)\asymp\sqrt{\kappa-t}
 \qquad(t\uparrow\kappa).
 \label{eq:b-asymptotic}
\end{equation}

In view of \eqref{eq:Thetap}, the factor multiplying
$b(t)^{-1}$ in $\Theta^{\prime}(t)$ has a finite positive limit
at $t=\kappa.$
Consequently,
\begin{equation}
 \Theta^{\prime}(t)\asymp
 \frac1{\sqrt{\kappa-t}}
 \qquad(t\uparrow\kappa).
 \label{eq:theta-asymptotic}
\end{equation}

It remains to determine the behavior of $J(t).$
In \eqref{eq:Jexplicit}, the factor $1-t^2$ remains
strictly positive at $t=\kappa,$ and the denominators have
finite positive limits. Furthermore,
since $0<a(\kappa)<1<n,$
\begin{equation*}
 \left(\frac{n-a(\kappa)}{n+a(\kappa)}\right)^2>0.
\end{equation*}
Hence the expression in square brackets in
\eqref{eq:Jexplicit} has a finite positive limit, and
\begin{equation}
 J(t)\asymp b(t)
 \asymp\sqrt{\kappa-t}
\qquad(t\uparrow\kappa).
 \label{eq:J-asymptotic}
\end{equation}

Combining \eqref{eq:theta-asymptotic} and
\eqref{eq:J-asymptotic}, we obtain
\begin{equation*}
 \mathcal E_n^{\prime}(t)=
 \frac{\Theta^{\prime}(t)}{J(t)}
 \asymp\frac1{\kappa-t}
\qquad(t\uparrow\kappa),
\end{equation*}
which proves \eqref{eq:endpoint-estimate}.
Integration gives
$\mathcal E_n(T)\to+\infty.$

Finally, $\Theta(T)\to\pi/2,$ and
\eqref{eq:LT} implies that $L_{h_T}\to0.$
\end{proof}

\begin{proof}[Proof of Theorem~\ref{thm:intro-entropy}]
Lemma~\ref{lem:maxent} gives the upper bound
$\mathcal S[h]\le\log(\pi/2)$ for every
$h\in\mathcal A_n^{\mathrm{ent}}.$
Conversely, if $T_j\uparrow\kappa,$
Lemmas~\ref{lem:admissible} and~\ref{lem:uniform}
give $h_{T_j}\in\mathcal A_n^{\mathrm{ent}}$ and
\begin{equation*}
 \mathcal S[h_{T_j}]
 =
 \log\Theta(T_j)
 \longrightarrow
 \log\frac{\pi}{2},
\end{equation*}
establishing \eqref{eq:intro-bound}.
The reconstruction and uniqueness assertions are contained in
Lemmas~\ref{lem:admissible} and~\ref{lem:uniform},
and the limiting behavior of $\mathcal E_n(T)$ and $L_{h_T}$ as
$T\uparrow\kappa$ is given by Lemma~\ref{lem:endpoint}.

It remains to prove that the supremum is not attained.
Suppose, to the contrary, that an admissible profile
$h\in\mathcal A_n^{\mathrm{ent}}$ satisfies
\begin{equation*}
 \mathcal S[h]=\log\frac{\pi}{2}.
\end{equation*}
By Lemma~\ref{lem:maxent}, its angular density
$p_h$ must equal $2/\pi$ almost everywhere on $[0,\pi/2].$
Since $p_h$ vanishes outside
$\bigl(\Theta(t(0^+)),\Theta(t(1^-))\bigr)$ and
$p_h\circ\Theta\circ t$ is continuous on $(0,1),$ it follows that
$\Theta(t(1^-))=\pi/2$ --- hence $\lim_{x\uparrow 1}t(x)=\kappa$ --- and
that $p_h(\Theta(t(x)))=2/\pi$ for every $x\in(0,1).$
Formula \eqref{eq:density} then implies that
\begin{equation*}
 t^{\prime}(x)=C\frac{J(t(x))}{\Theta^{\prime}(t(x))}
\qquad (0<x<1)
\end{equation*}
for the finite constant $C=\pi/(2L_h)>0.$
Consequently,
\begin{equation*}
 \frac{\dd}{\dd x}\mathcal E_n(t(x))=C,
\end{equation*}
and hence
\begin{equation}
 \mathcal E_n(t(x))=Cx+D
 \label{eq:nonattainment}
\end{equation}
for some constant $D.$
By Lemma~\ref{lem:endpoint}, since $t(x)\uparrow\kappa$
as $x\uparrow 1,$ the left-hand side of \eqref{eq:nonattainment}
tends to $+\infty,$ whereas its right-hand side remains bounded.
This contradiction proves that the entropy supremum is not attained.
\end{proof}

\begin{remark}[Entropy and brightness]
For the uniform-output profile $h_T,$
\begin{equation*}
 L_{h_T}=\frac{\Theta(T)}{\mathcal E_n(T)}.
\end{equation*}
Thus maximizing normalized angular entropy does not maximize
exiting power.
In fact, Lemma~\ref{lem:endpoint} shows that the
first-return
exiting power tends to zero along the family
approaching the entropy supremum. Therefore, the limiting
uniform angular law does not correspond to an admissible
profile carrying a positive amount of power in the
first-return component.
Imposing a positive lower bound on $L_{h_T}$ would produce
a different extremal problem.
\end{remark}

% ======================================================================
\section[Structure of the realizing profiles]{
Structure of the realizing profiles
}\label{sec:profile-structure}

The aim of this section is to prove
Theorem~\ref{thm:intro-abelian} and to examine the resulting profile
shape in the refractive-index regime of diamond
(Remark~\ref{rem:intro-diamond-index}). Throughout, we assume
$n>2/\sqrt3$ and $0<T<\kappa,$ and work with the realizing profile
$h_T\in\mathcal A_n^{\mathrm{ent}}$ and slope $t_T=-h_T^{\prime}$
constructed in Section~\ref{sec:entropy-realization} via
\eqref{eq:intro-reconstruction} and \eqref{eq:profile}.

\subsection[Abelian-integral structure and non-quadraticity]{
Abelian-integral structure and non-quadraticity
}

\begin{lemma}[Abelian-integral representation]
\label{lem:abelian}
The derivative
$\mathcal E_n^{\prime}(t)=\Theta^{\prime}(t)/J(t)$
belongs to $\mathbb R(t,a,b),$ where $a$ and $b$
are given by \eqref{eq:ab} (equivalently,
\eqref{eq:intro-cover}).
On the smooth projective model of this finite algebraic
cover,
\begin{equation*}
 \omega_n=\mathcal E_n^{\prime}(t)\,\dd t
\end{equation*}
is a meromorphic algebraic differential.
Hence $t_T$ is an inverse branch of an Abelian integral
after affine rescaling, and $h_T$ is recovered by one
further quadrature.
\end{lemma}

\begin{proof}
Dividing \eqref{eq:Thetap} by \eqref{eq:Jexplicit},
the common factor $1-t^2$ cancels and we obtain
\begin{align}
 \mathcal E_n^{\prime}(t)={}&
 \frac{(n+1)^2}{4n\left(1+t^2\right)b(t)^2}
 \Bigg[
 \frac{1}{(n\left(1-t^2\right)+b(t))^2}
 \left(\frac{n-a(t)}{n+a(t)}\right)^2
 \nonumber\\
 &\hspace{25mm}
 +
 \frac{1}{\left(\left(1-t^2\right)+nb(t)\right)^2}
 \left(\frac{1-na(t)}{1+na(t)}\right)^2
 \Bigg]^{-1}.
 \label{eq:Enprime-explicit}
\end{align}
Thus $\mathcal E_n^{\prime}(t)$ is a rational function of
$t$ and the two square roots $a(t)=\sqrt{1+\left(1-n^2\right)t^2}$ (from
Fresnel reflection at the upper boundary) and
$b(t)=\sqrt{\left(1+t^2\right)^2-4n^2t^2}$ (from Snell refraction and Fresnel
transmission at the lower face), so it belongs to the finite algebraic
extension $\mathbb R(t,a,b)$ of $\mathbb R(t).$ Equivalently, the
algebraic equations \eqref{eq:intro-cover} define a four-sheeted
branched cover of the $t$-line on which
$\omega_n=\mathcal E_n^{\prime}(t)\,\dd t$ is a meromorphic algebraic
differential; its primitive $\mathcal E_n(t)=\int_0^t\omega_n$ is
therefore an Abelian integral (generalizing elliptic integrals, in which
only a single square root of a cubic or quartic polynomial occurs).
Formula \eqref{eq:profile} then gives the inverse
representation of $t_T$ after affine rescaling of
$x,$ and $h_T(x)=\int_x^1 t_T(u)\,\dd u$ recovers the profile by one
further quadrature.
\end{proof}

\begin{lemma}[The profile is neither polygonal nor locally parabolic]
\label{lem:notparabolic}
For every $0<T<\kappa,$ the slope $t_T$ is not affine
on any nonempty open subinterval of $(0,1).$
Consequently, $h_T$ is neither affine (polygonal) nor quadratic (locally
parabolic) on any such interval.
\end{lemma}

\begin{proof}
Suppose, to the contrary, that $t_T(x)=c_1x+c_0$ on
a nonempty open interval $I\subset(0,1).$ Since $t_T^{\prime}>0$ on
$(0,1)$ by \eqref{eq:profileode}, we must have $c_1>0$ (which in
particular rules out a constant slope, i.e.\ a straight segment of
$h_T$). Hence $t_T(I)$ is a nonempty open subinterval of
$(0,\kappa),$ and substituting $t_T^{\prime}=c_1$ into \eqref{eq:profileode}
shows that
\begin{equation*}
 G(t)=\frac{J(t)}{\Theta^{\prime}(t)}
\end{equation*}
is constant (equal to $c_1/\mathcal E_n(T)$) on
$t_T(I).$
On $[0,\kappa),$ one has
$\kappa=\tan(\theta_c/2)<\tan\theta_c=\left(n^2-1\right)^{-1/2},$ so both
radicands $1+(1-n^2)t^2$ and $(1+t^2)^2-4n^2t^2$ in \eqref{eq:ab}
are strictly positive, as are all denominators in \eqref{eq:Jexplicit}
and \eqref{eq:Thetap}.
Since $G$ is therefore real analytic on
$(0,\kappa)$ (and continuous on $[0,\kappa)$),
the identity principle implies that it would
be constant throughout %
$(0,\kappa).$
This is impossible because $G(0)
=J(0)/\Theta^{\prime}(0)>0$
while $G(t)=1/\mathcal E_n^{\prime}(t)\to0$ as
$t\uparrow\kappa$ by Lemma~\ref{lem:endpoint}.
Because $h_T^{\prime}=-t_T,$ it follows that $h_T$ cannot
coincide with any polynomial of degree at most $2$ on a nonempty open
subinterval of $(0,1).$
\end{proof}

\begin{proof}[Proof of Theorem~\ref{thm:intro-abelian}]
The algebraic-cover and inverse Abelian-integral assertions are
established in Lemma~\ref{lem:abelian}, and the exclusion of locally
affine slopes --- hence of polygonal and locally parabolic arcs --- is
established in Lemma~\ref{lem:notparabolic}.
\end{proof}

\subsection{The resulting profile}

The initial question asked how a continuous diamond profile
could distribute the brightness of the
first-return component
evenly among its available directions. Exact transmission forced
the critical-slope condition \eqref{eq:intro-criterion};
Fresnel reflection and transmission replaced the unweighted ray map by
the weighted angular
measure \eqref{eq:intro-law}; Shannon entropy selected
the uniform law (Lemma~\ref{lem:maxent}); and
reconstruction returned the problem to the shape of the boundary. The
curve obtained in this way is not a parabola whose parameter has been
optimized. It is the inverse-Abelian profile determined by
\eqref{eq:profile}.

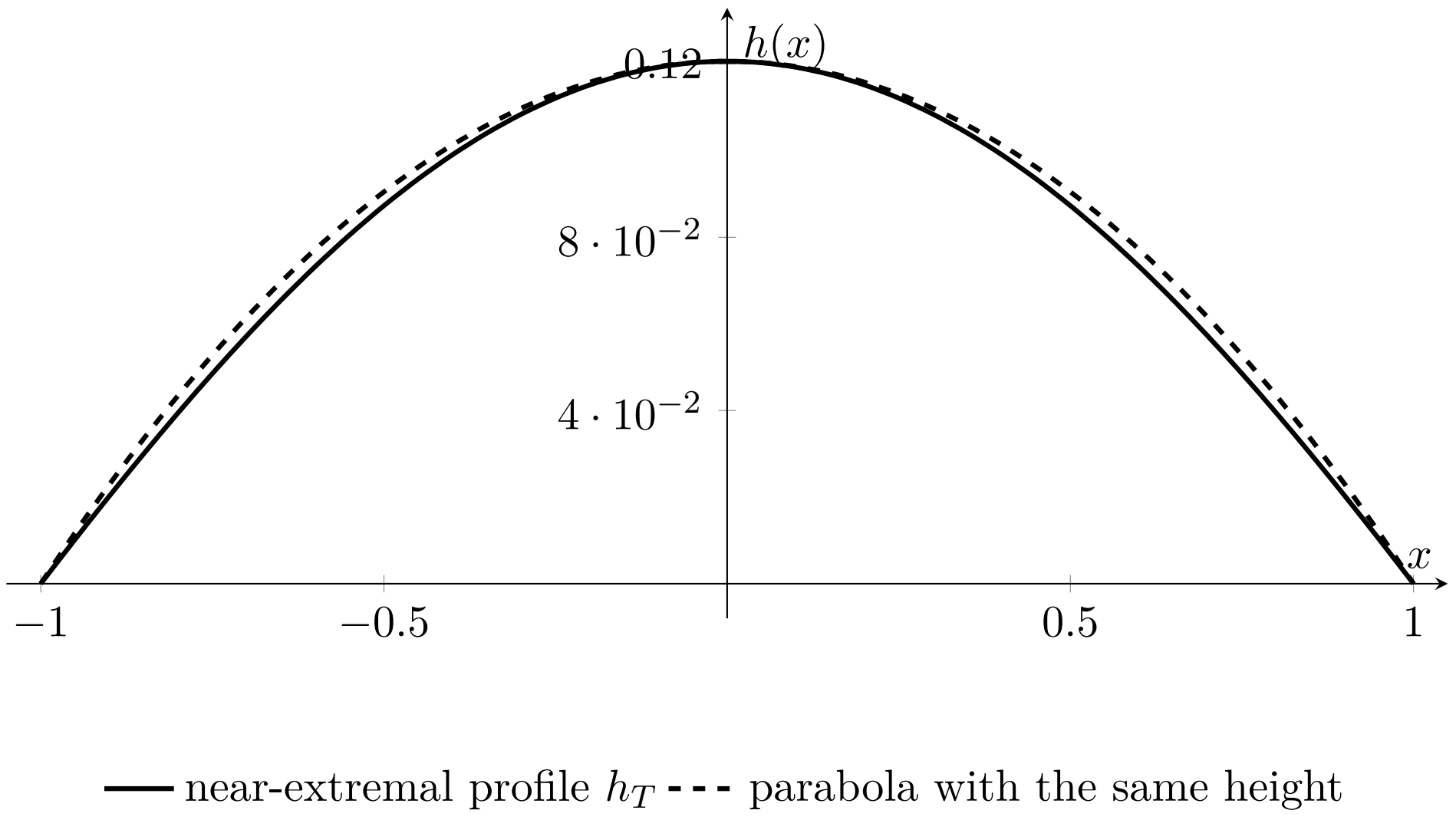
\begin{figure}[t]
\centering
\begin{tikzpicture}
\begin{axis}[
 width=0.88\textwidth,
 height=0.43\textwidth,
 axis lines=middle,
 xmin=-1.05,xmax=1.05,
 ymin=-0.008,ymax=0.133,
 xlabel={$x$},
 ylabel={$h(x)$},
 xtick={-1,-.5,0,.5,1},
 ytick={0,.04,.08,.12},
 legend style={
 at={(0.5,-0.22)},
 anchor=north,
 draw=none,
 legend columns=2
 },
 every axis plot/.append style={very thick}
]
\addplot[black,smooth] coordinates {
(-1.000,0.00000000)
(-0.950,0.01023666)
(-0.900,0.02025070)
(-0.850,0.02999907)
(-0.800,0.03943821)
(-0.750,0.04852509)
(-0.700,0.05721801)
(-0.650,0.06547734)
(-0.600,0.07326599)
(-0.550,0.08054977)
(-0.500,0.08729759)
(-0.450,0.09348155)
(-0.400,0.09907691)
(-0.350,0.10406208)
(-0.300,0.10841842)
(-0.250,0.11213018)
(-0.200,0.11518431)
(-0.150,0.11757035)
(-0.100,0.11928029)
(-0.050,0.12030849)
(0.000,0.12065159)
(0.050,0.12030849)
(0.100,0.11928029)
(0.150,0.11757035)
(0.200,0.11518431)
(0.250,0.11213018)
(0.300,0.10841842)
(0.350,0.10406208)
(0.400,0.09907691)
(0.450,0.09348155)
(0.500,0.08729759)
(0.550,0.08054977)
(0.600,0.07326599)
(0.650,0.06547734)
(0.700,0.05721801)
(0.750,0.04852509)
(0.800,0.03943821)
(0.850,0.02999907)
(0.900,0.02025070)
(0.950,0.01023666)
(1.000,0.00000000)
};
\addlegendentry{near-extremal profile $h_T$}

\addplot[black,dashed,smooth] coordinates {
(-1.000,0.00000000)
(-0.950,0.01176353)
(-0.900,0.02292380)
(-0.850,0.03348082)
(-0.800,0.04343457)
(-0.750,0.05278507)
(-0.700,0.06153231)
(-0.650,0.06967629)
(-0.600,0.07721702)
(-0.550,0.08415449)
(-0.500,0.09048869)
(-0.450,0.09621964)
(-0.400,0.10134734)
(-0.350,0.10587177)
(-0.300,0.10979295)
(-0.250,0.11311087)
(-0.200,0.11582553)
(-0.150,0.11793693)
(-0.100,0.11944508)
(-0.050,0.12034996)
(0.000,0.12065159)
(0.050,0.12034996)
(0.100,0.11944508)
(0.150,0.11793693)
(0.200,0.11582553)
(0.250,0.11311087)
(0.300,0.10979295)
(0.350,0.10587177)
(0.400,0.10134734)
(0.450,0.09621964)
(0.500,0.09048869)
(0.550,0.08415449)
(0.600,0.07721702)
(0.650,0.06967629)
(0.700,0.06153231)
(0.750,0.05278507)
(0.800,0.04343457)
(0.850,0.03348082)
(0.900,0.02292380)
(0.950,0.01176353)
(1.000,0.00000000)
};
\addlegendentry{parabola with the same height}
\end{axis}
\end{tikzpicture}

\caption{The unique uniform-output profile with
$n=2.407$ and $T=0.95\kappa,$ compared with the
parabola having the same endpoints and central height
(vertical scale stretched to display the departure).
The difference is modest near the center and increases
toward the sides; it is generated by the exact balance
between angular expansion and Fresnel loss.}
\label{fig:resulting-profile}
\end{figure}

Figure~\ref{fig:resulting-profile} illustrates this conclusion
for $n=2.407$ and $T=0.95\kappa.$
The half-width has been normalized to one.
The calculated values are
\begin{equation*}
 \kappa\approx0.217560,
 \qquad
 T\approx0.206682,
 \qquad
 \Theta(T)\approx1.266989,
\end{equation*}
with $h_T(0)\approx0.120653.$
The comparison parabola $h_{\mathrm{par}}(x)=h_T(0)(1-x^2)$
has the same endpoints and the same central height.

The geometric difference is governed directly by
\eqref{eq:profileode}: because $J(t)/\Theta^{\prime}(t)$ decreases toward zero
as $t\uparrow\kappa,$ the curvature $\left|h_T^{\prime\prime}(x)\right|=t_T^{\prime}(x)$ is slightly
larger than that of $h_{\mathrm{par}}$ near the center and drops
toward the edges. As a result, $h_T$ lies below $h_{\mathrm{par}}$
on $(-1,1)\setminus\{0\}$ and keeps its endpoint slope at
$t_T(1)=T\approx0.2067<\kappa,$ whereas the comparison parabola has
endpoint slope $2h_T(0)\approx0.2413>\kappa$ and therefore violates
the critical-slope condition \eqref{eq:intro-criterion} near
$x=\pm1.$

The figure is illustrative;
Lemma~\ref{lem:notparabolic} supplies the analytical
conclusion.

The example also shows why the final classification is needed.
A drawing alone might suggest that a parabola is an adequate
description. The reconstruction equation proves otherwise:
uniform angular output forces the local rate of change of slope
to be $J/\Theta^{\prime},$ and the exact Snell--Fresnel expressions
turn its primitive into an Abelian integral.
The Abelian
structure is therefore not imported into an
elementary optical problem; it is what remains after that problem
has been followed without approximation.

The limiting behavior established in
Lemma~\ref{lem:endpoint} gives a further qualification
to this conclusion. The profiles $h_T$ distribute the
first-return
exiting power uniformly over angular intervals approaching the
entire transmissible range, but the total power carried by that
component
tends to zero. Thus the entropy supremum describes a
limiting distribution rather than an attainable optical profile
of positive output power. This distinction is intrinsic to the
normalization in \eqref{eq:intro-law} and does not affect the
exact reconstruction or the uniqueness of the profiles for
$T<\kappa.$

% ======================================================================
\section[Higher-order reflections]{
Higher-order reflections}
\label{sec:higher-order}

In this final section we prove
Theorem~\ref{thm:intro-higher-order} and evaluate the resulting
higher-order reflection bound along the near-extremal family $h_T$ of
Theorem~\ref{thm:intro-entropy}, establishing the asymptotic and
numerical behavior summarized in
Remark~\ref{rem:intro-higher-order-values}.

\begin{proof}[Proof of Theorem~\ref{thm:intro-higher-order}]
Let $h\in\mathcal A_n^{\mathrm{ent}}$ with $t=-h^{\prime},$ and consider a
ray entering normally at $x\in(0,1)$ with polarization
$k\in\{s,p\}.$ By Section~\ref{sec:fresnel}, it enters the lower face
with transmittance $T_0,$ reflects at the upper boundary with
reflectance $R_k(\alpha)$ (where $\alpha=\arctan t(x)$), and strikes
the lower face at internal incidence angle $2\alpha<\theta_c.$ At this
first return to the lower face, the fraction
$T_0 R_k(\alpha)\left(1-R_k(2\alpha)\right)$ is transmitted into air as the
first-return component, while the remaining fraction
$Q_k(t(x))=T_0 R_k(\alpha)R_k(2\alpha)$ is reflected back into the
profile. Averaging over the two polarizations shows that the retained
power density at entry point $x$ is $Q(t(x))=\left(Q_s(t(x))+Q_p(t(x))\right)/2.$

At every subsequent boundary encounter of any descendant ray, the
Fresnel reflectances and transmittances are nonnegative and sum to $1.$
By conservation of energy, the total power carried out through the lower
face by all later descendants originating from $x$ cannot exceed
$Q(t(x)).$ Integrating over $x\in(0,1)$ yields
\begin{equation}
 \mathcal L_{\mathrm{later}}(h)
 \le
 \int_0^1 Q(t(x))\,\dd x.
 \label{eq:later-bound}
\end{equation}
Let $\mu_h^{(\mathrm{later})}$ denote the nonnegative Borel measure
on $[0,\pi/2)$ of exit-angle magnitudes carried by these later
descendants, so that $\mu_h^{(\mathrm{tree})}=\mu_h^{(1)}+\mu_h^{(\mathrm{later})}$
is the measure combining the first-return component \eqref{eq:law} with
its later descendants (excluding the component transmitted through the
upper boundary). Since $\mu_h^{(\mathrm{later})}$ is a nonnegative
measure of total mass $\mathcal L_{\mathrm{later}}(h),$
\eqref{eq:later-bound} gives
\begin{equation*}
 \|\mu_h^{(\mathrm{tree})}-\mu_h^{(1)}\|_{\mathrm{TV}}
 =
 \mu_h^{(\mathrm{later})}\bigl([0,\pi/2)\bigr)
 =
 \mathcal L_{\mathrm{later}}(h)
 \le
 \int_0^1 Q(t(x))\,\dd x,
\end{equation*}
completing the proof.
\end{proof}

\begin{lemma}[Behavior of the bound along the realizing family]
\label{lem:higher-order-limit}
For $n>1$ and every $t\in[0,\kappa)$ with $\alpha=\arctan t,$
\begin{equation}
 J(t)+Q(t)=\frac{T_0}{2}\bigl(R_s(\alpha)+R_p(\alpha)\bigr).
 \label{eq:JQ-sum}
\end{equation}
Moreover, if $n>2/\sqrt3$ and $h_T\in\mathcal A_n^{\mathrm{ent}}$
is the realizing profile of Theorem~\ref{thm:intro-entropy} with slope
$t_T=-h_T^{\prime},$ then
\begin{equation}
 \lim_{T\uparrow\kappa}\int_0^1 Q\left(t_T(x)\right)\,\dd x
 =
 Q(\kappa)
 =
 \frac{T_0}{2}\Bigl(
 R_s\bigl(\tfrac{\theta_c}{2}\bigr)
 +
 R_p\bigl(\tfrac{\theta_c}{2}\bigr)
 \Bigr).
 \label{eq:Q-limit}
\end{equation}
\end{lemma}

\begin{proof}
Adding \eqref{eq:intro-J} and the definition of $Q(t)$ in
Theorem~\ref{thm:intro-higher-order} eliminates the factors
$R_k(2\alpha)$ and yields \eqref{eq:JQ-sum}.

For \eqref{eq:Q-limit}, observe that $Q$ extends continuously to
$[0,\kappa],$ with $R_k(\theta_c)=1$ for $k\in\{s,p\}$ giving the
right-hand expression for $Q(\kappa).$ Changing variables
$u=t_T(x)$ via \eqref{eq:profileode} yields
\begin{equation*}
 \int_0^1 Q\left(t_T(x)\right)\,\dd x
 =
 \frac{1}{\mathcal E_n(T)}\int_0^T Q(u)\,\mathcal E_n^{\prime}(u)\,\dd u.
\end{equation*}
Given $\varepsilon>0,$ choose $t_1\in(0,\kappa)$ such that
$|Q(u)-Q(\kappa)|<\varepsilon$ for all $u\in\left[t_1,\kappa\right].$ Then for
every $T\in(t_1,\kappa),$ since $\mathcal E_n^{\prime}>0,$
\begin{equation*}
 \left|\int_0^1 Q(t_T(x))\,\dd x - Q(\kappa)\right|
 \le
 \frac{1}{\mathcal E_n(T)}
 \int_0^{t_1}\bigl|Q(u)-Q(\kappa)\bigr|\mathcal E_n^{\prime}(u)\,\dd u
 +
 \varepsilon\,\frac{\mathcal E_n(T)-\mathcal E_n(t_1)}{\mathcal E_n(T)}.
\end{equation*}
By Lemma~\ref{lem:endpoint}, $\mathcal E_n(T)\to+\infty$ as
$T\uparrow\kappa,$ so the first term on the right vanishes in the
limit while the second is bounded by $\varepsilon.$ Since
$\varepsilon>0$ is arbitrary, \eqref{eq:Q-limit} follows.
\end{proof}

In particular, for $n=2.407,$ evaluating
\eqref{eq:JQ-sum} via Section~\ref{sec:fresnel} shows that
$J(t)+Q(t)$ remains in $[0.1415,0.1429]$ across $[0,\kappa),$
while \eqref{eq:Q-limit} gives $Q(\kappa)\approx 0.1429,$ yielding the
values reported in Remark~\ref{rem:intro-higher-order-values} (where
$L_{h_T}=\Theta(T)/\mathcal E_n(T)$ and
$\int_0^1 Q\left(t_T(x)\right)\,\dd x=\int_0^1 (J+Q)(t_T(x))\,\dd x - L_{h_T}$).

\section*{AI declaration} AI-assisted tools were used only to suggest minor revisions of wording and presentation. The authors developed, checked, and take full responsibility for all mathematical statements, proofs, and arguments in the manuscript.

\end{document}